\documentclass[11pt,letterpaper]{article}
\usepackage[margin=0.9in,top=0.85in,bottom=0.85in]{geometry}
\usepackage{amsmath,amssymb,amsthm}
\usepackage[justification=centering]{caption}
\usepackage{enumitem}

\usepackage{tikz}
\usepackage[hidelinks,hyperfootnotes=false]{hyperref}

\newtheorem{theorem}{Theorem}[section]
\newtheorem{lemma}[theorem]{Lemma}
\newtheorem{observation}[theorem]{Observation}
\newtheorem{conjecture}[theorem]{Conjecture}
\newtheorem{problem}[theorem]{Problem}
\newtheorem{claim}[theorem]{Claim}

\title{Graphs of maximum degree $k \ge 4$ are packing $(1^{k-1},2^2)$-colorable}
  
\author{Xinmin Hou$^{a,c}$, Xujun Liu$^b$, Xiangyang Wang$^a$\\
	\small$^a$ School of Mathematical Sciences,\\
			\small University of Science and Technology of China, Hefei 230026, Anhui, China\\
    \small$^b$ Department of Applied Mathematics, School of Mathematics and Physics,\\
    \small Xi'an Jiaotong-Liverpool University, Suzhou 215123, Jiangsu, China\\
			\small$^c$ Hefei National Laboratory,\\
\small University of Science and Technology of China, Hefei 230088, Anhui, China\\
\small Email: xmhou@ustc.edu.cn (X. Hou), xujun.liu@xjtlu.edu.cn (X. Liu), wangxiangyang@mail.ustc.edu.cn (X. Wang)
}
\date{}
\begin{document}

\maketitle


\begin{abstract}
An $i$-independent set is a vertex set whose pairwise vertex distance is at least $i+1$. A packing $(1^k,2^{\ell})$-coloring of a graph is a partition of its vertex set into $k$ independent sets and $\ell$ $2$-independent sets. Brooks' Theorem says every connected graph $G$ of maximum degree $k$ ($k$-degree) is packing $(1^k)$-colorable unless $G$ is the complete graph or an odd cycle.  Mortada and Togni proved every $k$-degree graph has a packing $(1^{k-1}, 2^k)$-coloring. They also conjectured that every $k$-degree graph is packing $(1^{k-1}, 2^{k-1}, 3)$-colorable, for all $k \ge 3$, and asked whether every $(k-1)$-saturated $k$-degree graph is packing $(1^{k-1},2^2)$-colorable.

In this paper, we prove an analogue result of Brooks' Theorem that for every $k\ge4$, every $k$-degree graph has a packing $(1^{k-1},2^2)$-coloring. Our result is the best possible due to constructions of $k$-degree graphs without a packing $(1^{k-1},2)$-coloring. As a corollary of our result, the conjecture and open problem of Mortada and Togni are answered in the positive.

\end{abstract}

\section{Introduction}\label{sec:1}

All graphs in this paper are simple and finite. For vertices $u,v$ of
a graph $G$, let $\operatorname{dist}_G(u,v)$ denote their distance. An $i$-independent set is a vertex set whose pairwise vertex distance is at least $i+1$. Given a sequence
$S=(s_1,\ldots,s_m)$ of positive integers, a packing $S$-coloring of $G$ is a partition of
$V(G)$ into sets $V_1,\ldots,V_m$, such that each $V_i$ is $s_i$-independent. In particular, a packing $(1^k,2^{\ell})$-coloring partitions $V(G)$ into $\ell$ independent
sets and $\ell$ $2$-independent sets.

A greedy coloring gives $\chi(G)\le k+1$ for every graph $G$ of maximum
degree at most $k$. By Brooks' theorem~\cite{brooks}, if $G$ is connected,
then equality holds if and only if $G=K_{k+1}$ or $k=2$ and $G$ is an odd
cycle. We show that for $k\ge4$, every such graph admits a proper
$(k+1)$-coloring in which two color classes are $2$-independent.
Since a $2$-independent set in $G$ is an independent set in its square $G^2$, the chromatic
number $\chi(G^2)$ is the minimum number of $2$-independent sets needed to partition $V(G)$.
Wegner~\cite{wegner} conjectured that every planar graph $G$ with maximum degree
$\Delta$ satisfies
\[
  \chi(G^2)\le
  \begin{cases}
    7, & \Delta\le 3,\\
    \Delta+5, & 4\le\Delta\le 7,\\
    \lfloor 3\Delta/2\rfloor+1, & \Delta\ge 8.
  \end{cases}
\]
Packing $(1^k,2^{\ell})$-colorings interpolate between ordinary colorings and square
colorings by requiring $k$ color classes to be independent in $G$ and the other
$\ell$ to be independent in $G^2$~\cite{choi}.

Packing colorings were introduced by Goddard, Hedetniemi, Hedetniemi, Harris, and Rall~\cite{goddard}, and packing $S$-colorings
by Goddard and Xu~\cite{xu}. See~\cite{survey} for a survey. For work on subcubic graphs,
see~\cite{bresar,elzein,gastineau,liu}. Hou, Liu and Wang~\cite{hou} proved a conjecture of
Liu, Zhang and Zhang~\cite{liu} that every connected subcubic graph other than the Petersen
graph is packing $(1,1,2,2)$-colorable. Their result also implies a solution to a conjecture of Bresar, Klavzar, Rall, and Wash~\cite{bresar} and an open problem of Gastineau and Togni~\cite{gastineau} that the packing chromatic number of the 1-subdivision of subcubic graphs are bounded by $5$ . For $k\ge3$, Mortada and Togni~\cite{mortada} proved
that graphs of maximum degree at most $k$ are packing $(1^{k-1},2^k)$-colorable. They also
posed the following conjecture and open problem.

\begin{conjecture}[{\cite[Conjecture~6.1]{mortada}}]\label{mortada}
Let $k\ge3$. Every graph of maximum degree at most $k$ is packing $(1^{k-1},2^{k-1},3)$-colorable.
\end{conjecture}

\begin{problem}[{\cite[Problem~2]{mortada}}]
Prove or disprove the following statement. Let $G$ be a graph of maximum degree at most $k$.
If each vertex of degree $k$ has at most $k-1$ neighbors of degree $k$, then $G$ is packing
$(1^{k-1},2^2)$-colorable.
\end{problem}

The case $k=3$ of the conjecture was proved by Liu, Zhang and Zhang~\cite{liu}. For Problem~\ref{mortada}, the case $k = 2$ is trivial, and the case $k = 3$ was proved by Mortada and Togni~\cite{MT24}. Our main result is the following.

\begin{theorem}\label{thm:main}
Let $k\ge4$. Every graph with maximum degree at most $k$ is packing
$(1^{k-1},2^2)$-colorable.
\end{theorem}

In particular, Theorem~\ref{thm:main} confirms Conjecture~6.1 of
\cite{mortada} and answers Problem~2 of \cite{mortada} for all $k\ge4$.
The theorem is sharp in two respects. First, the $k$-regular graph of diameter
two obtained from two disjoint copies of $K_k$ by adding a perfect matching
admits neither a packing $(1^{k-2},2^3)$-coloring nor a packing
$(1^{k-1},2)$-coloring. Second, the condition $k\ge4$ is also necessary.
In $C_5$, every independent set has at most two vertices and every $2$-packing
has at most one, so $C_5$ admits no packing $(1,2,2)$-coloring. In the
Petersen graph, viewed as the graph on the $2$-subsets of $\{1,\ldots,5\}$
in which disjoint sets are adjacent, every independent set of size four
consists of the four $2$-subsets containing a fixed element; any two such
independent sets intersect, so two disjoint independent sets cover at most
seven vertices, while two $2$-independent sets cover at most two more (as the graph
has diameter two). By \cite{hou} and an easy check for graphs of maximum
degree at most two, $C_5$ and the Petersen graph are the only connected
exceptions for $k=2$ and $k=3$, respectively.

\begin{figure}[htbp]
    \centering
    \begin{tikzpicture}[
        vertex/.style={circle, fill=black, inner sep=1.6pt},
        edge/.style={thick},
        scale = 0.8
    ]
        \draw[thick] (0, 0) ellipse (0.75cm and 1.8cm);
        \draw[thick] (3.5, 0) ellipse (0.75cm and 1.8cm);

        \node at (0, 2.2) {$K_{k}$};
        \node at (3.5, 2.2) {$K_{k}$};

        \node[vertex] (L1) at (0, 1.1) {};
        \node[vertex] (L2) at (0, 0.3) {};
        \node at (0, -0.35) {$\vdots$};
        \node[vertex] (L3) at (0, -1.1) {};

        \node[vertex] (R1) at (3.5, 1.1) {};
        \node[vertex] (R2) at (3.5, 0.3) {};
        \node at (3.5, -0.35) {$\vdots$};
        \node[vertex] (R3) at (3.5, -1.1) {};

        \draw[edge] (L1) -- (R1);
        \draw[edge] (L2) -- (R2);
        \draw[edge] (L3) -- (R3);
    \end{tikzpicture}
    \caption{The graph obtained by joining two copies of $K_k$ with a perfect matching. \\
It has diameter $2$ and does not admit a packing $(1^{k-2}, 2^3)$- or $(1^{k-1}, 2)$-coloring.}
    \label{fig:kk-matching}
\end{figure}
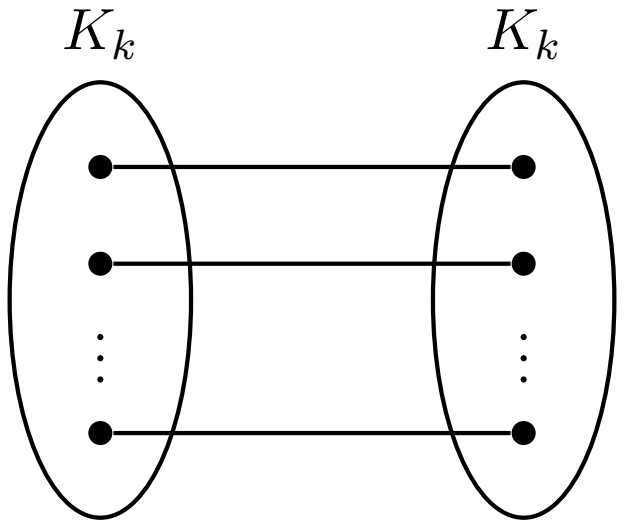

\noindent\textbf{Notation.} For a vertex $v$ and a set $X$ of vertices of a graph $G$, let $N(v)$ be the neighborhood of $v$,
$N(X)=\bigl(\bigcup_{x\in X}N(x)\bigr)\setminus X$ and $N[X]=X\cup N(X)$. For a subgraph $H$ of $G$, let $d_H(v)$ denote the number of neighbors
of $v$ in $V(H)$. The square $G^2$ has vertex set $V(G)$, two vertices being adjacent if
their distance in $G$ is one or two; $G^2[X]$ is its subgraph induced by $X$.

\medskip

\noindent\textbf{Outline of the proof.} We establish structural properties in Section~\ref{sec:2}, identify the obstruction to the desired coloring in Section~\ref{sec:triangles}, and use a sequence of moves and recolorings to complete the proof in Section~\ref{sec:4}.

\section{Preliminaries}\label{sec:2}

Any packing $(1^{k-1},2^2)$-coloring of a graph induces a packing $(1^{k-1},2^2)$-coloring of each of its subgraphs, because distances in a subgraph are at least as large as in the host graph. If $G$ has maximum degree at
most $k$ but is not $k$-regular, take two disjoint copies of $G$ and join every vertex of degree
less than $k$ to its copy. The new graph contains $G$, has maximum degree at most $k$, and has
larger minimum degree. After at most $k$ such steps we reach a $k$-regular graph containing $G$, and
its components can be colored separately. Hence it suffices to prove Theorem~\ref{thm:main} for
connected $k$-regular graphs.

From now on, $k\ge4$ is fixed and $G$ is a connected $k$-regular graph with no packing
$(1^{k-1},2^2)$-coloring. We derive a contradiction at the end of Section~\ref{sec:4}.

\subsection{Optimal Configuration}

Let $A=\{1,\ldots,k-1\}$ be the set of colors used for the 1-packings. A \emph{configuration} is a
pair $(R,\varphi)$, where $R\subseteq V(G)$ and $\varphi$ is a proper coloring of $G-R$ using colors
from $A$. Vertices in $R$ are called \emph{red}, and all other vertices are called \emph{ordinary}.
A configuration $(R,\varphi)$ is \emph{optimal} if:
\begin{enumerate}
\item[(I)] $|R|$ is minimum; and
\item[(II)] subject to (I), the number of edges $e(G[R])$ is maximum.
\end{enumerate}

For any configuration $(R,\varphi)$, let $F_R=G^2[R]$. If $F_R$ is bipartite with bipartition
$(X,Y)$, then every two vertices in $X$ (or in $Y$) are at distance at least three in $G$, meaning
$X$ and $Y$ are 2-independent sets. Together with the color classes of $\varphi$, this yields a packing
$(1^{k-1},2^2)$-coloring of $G$, a contradiction. Hence, $F_R$ is not bipartite for any
configuration $(R,\varphi)$ of $G$.

We first establish several basic structural properties of an optimal configuration.

\begin{observation}\label{result:2.1}
Let $(R,\varphi)$ be an optimal configuration. Then every red vertex $x$ has ordinary neighbors of
all $k-1$ colors in $A$. Consequently, $\Delta(G[R])\le1$.
\end{observation}
\begin{proof}
If a red vertex $x$ misses some color $c\in A$ in its neighborhood, then moving $x$ from $R$ to
$V(G)\setminus R$ and coloring it with $c$ yields a configuration with fewer red vertices,
contradicting (I). Since $G$ is $k$-regular and $x$ has at least $k-1$ ordinary neighbors, $x$ has
at most one red neighbor, so $\Delta(G[R])\le1$.
\end{proof}

Let $(R,\varphi)$ be an optimal configuration. By Observation~\ref{result:2.1}, each component of
$G[R]$ is either an isolated vertex or an edge. A red vertex $x$ is \emph{exposed} if
$d_{G[R]}(x)=0$, and \emph{paired} if $d_{G[R]}(x)=1$; the unique red neighbor of a paired vertex is
called its \emph{mate}. For an exposed red vertex $x$, since $x$ has $k$ ordinary neighbors and all
$k-1$ colors of $A$ appear on $N(x)$, exactly one color appears twice on $N(x)$ (called the
\emph{double color} at $x$), while each of the remaining $k-2$ colors appears once (called
\emph{unique colors} at $x$).

\begin{claim}\label{clm:1}
Let $(R,\varphi)$ be an optimal configuration. If $x$ and $y$ are mates, then:
\begin{enumerate}
\item[(a)] both $N(x)\setminus\{y\}$ and $N(y)\setminus\{x\}$ contain exactly one vertex of each
color in $A$; and
\item[(b)] for every $x'\in N(x)\setminus\{y\}$, $x'$ has neighbors of all $k-2$ colors in
$A\setminus\{\varphi(x')\}$.
\end{enumerate}
\end{claim}
\begin{proof}
(a) Since $x$ is paired with $y$ and $G$ is $k$-regular, $N(x)\setminus\{y\}$ consists of $k-1$
ordinary vertices. By Observation~\ref{result:2.1}, all $k-1$ colors of $A$ appear on
$N(x)\setminus\{y\}$, so each color appears exactly once; the same holds for $y$.

(b) Suppose to the contrary that some $x'\in N(x)\setminus\{y\}$ has no neighbor of color $c\in
A\setminus\{\varphi(x')\}$. By (a), $\varphi(x')$ appears only once on $N(x)\setminus\{y\}$ (namely
at $x'$). Thus, recoloring $x'$ with $c$ and assigning the original color $\varphi(x')$ of $x'$ to
$x$ yields a proper coloring of $G-(R\setminus\{x\})$, contradicting the minimality of $|R|$.
\end{proof}

\paragraph{Exchange operation.} Let $(R,\varphi)$ be a configuration and let $x\in R$. An ordinary
neighbor $y$ of $x$ is \emph{unique at $x$} if its color occurs only once among the ordinary
neighbors of $x$. If $y$ is unique at $x$, then we can \emph{exchange} $x$ and $y$, which means
replacing $R$ with $R'=(R\setminus\{x\})\cup\{y\}$ and assigning color $\varphi(y)$ to $x$. Clearly,
this produces a valid configuration $(R',\varphi')$ with $|R'|=|R|$.

\begin{observation}\label{result:2.2}
Let $(R,\varphi)$ be an optimal configuration, and let $(R',\varphi')$ be obtained by exchanging a
red vertex $x$ with an ordinary neighbor $y$ whose color is unique at $x$. If $x$ is exposed, then $y$ has no red neighbor other than $x$, and
$(R',\varphi')$ is also optimal.
\end{observation}
\begin{proof}
Since $x$ is exposed, the exchange removes no red edge. If $y$ had a red neighbor other than $x$,
the exchange would add a red edge while keeping $|R|$ fixed, contrary to (II). Thus the number of
red edges is unchanged, so the resulting configuration is optimal.
\end{proof}

Throughout the rest of this paper, we assume that $(R,\varphi)$ is an optimal configuration. In the
following two subsections, we analyze the structures in $G$ corresponding to components of $F_R$.

\subsection{Star structures in optimal configurations}

\begin{lemma}\label{result:2.3}
Let $z$ be an ordinary vertex with at least three red neighbors, and let $x$ be a red neighbor of
$z$. Then $x$ is exposed, its $k-1$ neighbors $u_1,\ldots,u_{k-1}$ other than $z$ have pairwise
distinct colors, and for each $j\in\{1,\ldots,k-1\}$, $u_j$ becomes unique at $x$ after a suitable
recoloring of $z$ that preserves the optimality of the configuration. In particular, $x$ is the
unique red neighbor of each $u_j$. Consequently, the red neighbors of $z$ form a component of $F_R$
that is a complete graph.
\end{lemma}
\begin{proof}
If $x$ is not exposed, then $x$ is paired with another red vertex. By Claim~\ref{clm:1}(b), $z$ has
at least $k-2$ ordinary neighbors, contradicting the assumption that $z$ has at least three red
neighbors. Thus, $x$ is exposed, and its $k-1$ neighbors $u_1,\ldots,u_{k-1}$ other than $z$ are all
ordinary. Since $z$ has at least three red neighbors and $G$ is $k$-regular, $z$ has at most $k-3$
ordinary neighbors. Hence, at least two colors in $A$ are available for $z$ (i.e., do not appear on
$N(z)\setminus R$). Note that recoloring $z$ with any available color preserves the properness of
$\varphi$ and leaves $R$ unchanged, thus yielding another optimal configuration.

Suppose that some color $\alpha\in A$ is missing from $\{u_1,\ldots,u_{k-1}\}$. By
Observation~\ref{result:2.1}, $x$ must have a neighbor of color $\alpha$, which forces
$\varphi(z)=\alpha$. However, recoloring $z$ with another available color $\beta\ne\alpha$ would
leave $x$ with no neighbor of color $\alpha$, contradicting Observation~\ref{result:2.1} for the
resulting optimal configuration. Therefore, $u_1,\ldots,u_{k-1}$ have pairwise distinct colors.

For any fixed $j\in\{1,\ldots,k-1\}$, since at least two colors are available for $z$, we can assign
$z$ an available color different from $\varphi(u_j)$. In the resulting optimal configuration,
$\varphi(u_j)$ appears only once on $N(x)$, so $u_j$ is unique at $x$. Exchanging $x$ and $u_j$
yields another optimal configuration. By (II), $u_j$ has no red neighbor other than $x$; otherwise,
after exchange, $e(G[R])$ increases, a contradiction. Since $x$ is exposed and none of
$u_1,\ldots,u_{k-1}$ has a red neighbor other than $x$, every red vertex at distance at most two
from $x$ in $G$ must be adjacent to $z$. Because $x$ was chosen arbitrarily among the red neighbors
of $z$, the set $N(z)\cap R$ induces a complete component in $F_R$.
\end{proof}

We call such an ordinary vertex $z$ (with $|N(z)\cap R|\ge3$) a \emph{center}, and the corresponding
complete component $N(z)\cap R$ of $F_R$ a \emph{star-component}.

\subsection{Bracelet structures in optimal configurations}

Let $x,x'$ be adjacent in $F_R$ but not in a star-component. If they are not mates, they have a
common neighbor $y$. Such a vertex $y$ is ordinary as $\Delta(G[R])\le1$, and $x,x'$ are its only
red neighbors, since otherwise $y$ would be a center and $x,x'$ would lie in a star-component. We
call $y$ a \emph{link} of $x$ and $x'$. A link determines the pair it links, so distinct pairs have
distinct links. A link at an exposed vertex has its double color, since otherwise it would be unique
there, contrary to Observation~\ref{result:2.2}.

\begin{lemma}\label{result:2.4}
Let $C$ be an odd cycle of $F_R$ that does not lie in a star-component, and let $m=|V(C)|$.
Then $C$ is a component of $F_R$, and there exist a color $\gamma\in A$, an ordering
$x_1,\ldots,x_m$ of $V(C)$ along $C$, and common neighbors $y_j$ of $x_j$ and $x_{j+1}$ of color
$\gamma$, for $1\le j<m$ in \textup{(T1)} and $1\le j\le m$ in \textup{(T2)}, such that one of the
following holds:
\begin{enumerate}
\item[(T1)] $x_1$ and $x_m$ are mates, $x_2,\ldots,x_{m-1}$ are exposed, and $O=x_1y_1x_2y_2\cdots
y_{m-1}x_mx_1$ is an induced cycle of length $2m-1$ in $G$;
\item[(T2)] all $x_j$ are exposed (with $x_{m+1}=x_1$), and $O=x_1y_1x_2y_2\cdots x_my_mx_1$ is an
induced cycle of length $2m$ in $G$.
\end{enumerate}
Moreover, $O$ satisfies the following three properties:
\begin{itemize}
\item \textup{(Rotation property)} For any independent set $S$ of the cycle $O$ with $|S|=|V(O)|-m$,
replacing $R$ with $(R\setminus V(O))\cup (V(O)\setminus S)$ and coloring all vertices of $S$ with
$\gamma$ (while keeping $\varphi$ unchanged outside $O$) yields an optimal configuration.
\item \textup{(Isolation property)} Every vertex of $O$ has no red neighbor outside $O$, and its
$k-2$ neighbors outside $O$ are ordinary, have the $k-2$ colors in $A\setminus\{\gamma\}$ (one
each), and also have no red neighbor outside $O$. In particular, every vertex of $O$ is at distance
at least three in $G$ from every red vertex outside $O$.
\item \textup{(Adjacency property)} In case \textup{(T2)}, no vertex outside $O$ is adjacent to two
distinct vertices at even distance on $O$. In case \textup{(T1)}, and in case \textup{(T2)} with
$m\ge5$, no vertex outside $O$ is adjacent to two nonadjacent vertices of $O$.
\end{itemize}
\end{lemma}

We call $O$ a \emph{bracelet} of type (T1) or (T2), and $\gamma$ its \emph{color}. The configurations
obtained from the rotation property agree with $(R,\varphi)$ outside $V(O)$, and all three
properties remain valid when $(R,\varphi)$ is replaced by any of them. By the adjacency property and
the fact that $O$ is induced, any two consecutive vertices of $C$ that are not mates have a unique
common neighbor in $G$, namely their link $y_j$.

\begin{proof}
Every edge of $C$ either joins two mates or joins two vertices having a link. Every edge of $C$
incident with an exposed vertex is of the second kind, and any corresponding link has the double
color at that exposed vertex.

We first show that if $C$ contains a paired vertex, then it contains exactly two paired vertices,
which are mates.

\begin{claim}\label{clm:2}
Let $z_0,\ldots,z_\ell$ $(\ell\ge1)$ be distinct red vertices in the component of $F_R$ containing
$C$ such that $z_0$ and $z_\ell$ are paired, $z_1,\ldots,z_{\ell-1}$ are exposed, and $z_{j-1},z_j$
have a link $w_j$ for each $1\le j\le\ell$, where all $w_j$ have the same color $\gamma$. Then $z_0$
and $z_\ell$ are mates.
\end{claim}
\begin{proof}
Suppose to the contrary that $z_0$ and $z_\ell$ are not mates. Since $z_1,\ldots,z_{\ell-1}$ are
exposed and $z_0$ is paired with a vertex other than $z_\ell$, there are no edges of $G$ among
$\{z_0,\ldots,z_\ell\}$, so $\{z_0,\ldots,z_\ell\}$ is an independent set. Moreover, the links
$w_1,\ldots,w_\ell$ are pairwise distinct. For each $0<j<\ell$, the exposed vertex $z_j$ has two
neighbors $w_j,w_{j+1}$ of color $\gamma$ (the double color at $z_j$), and hence no other neighbors
of color $\gamma$. Applying Claim~\ref{clm:1}(a) to each of $z_0,z_\ell$ and its mate shows that
$w_1$ and $w_\ell$ are their respective unique neighbors of color $\gamma$. Consequently, no vertex
in $\{z_0,\ldots,z_\ell\}$ has a neighbor of color $\gamma$ outside $\{w_1,\ldots,w_\ell\}$.
Therefore, replacing $R$ with $(R\setminus\{z_0,\ldots,z_\ell\})\cup\{w_1,\ldots,w_\ell\}$ and
coloring $z_0,\ldots,z_\ell$ with $\gamma$ yields a valid configuration with $|R|-1$ red vertices,
contradicting the minimality of $|R|$.
\end{proof}

Suppose first that $C$ contains a paired vertex $z$. Traverse $C$ from $z$ in one direction, and let
$z'$ be the first paired vertex encountered after $z$ (a priori, $z'=z$ is possible). If the segment
of $C$ from $z$ to $z'$ has internal vertices, then they are all exposed, consecutive ones share a
link, and hence they all have the same double color $\gamma$; consequently, every edge of this
segment is realized by a link of color $\gamma$. If $z'=z$, then since $m\ge3$, $z$ is joined to its
two neighbors on $C$ by two links of color $\gamma$, which is impossible for a paired vertex by
Claim~\ref{clm:1}(a). Hence $z'\ne z$. Furthermore, $z'$ is the mate of $z$: if $z$ and $z'$ are
consecutive on $C$ and $zz'\notin E(G)$, they must share a link $w_1$, so Claim~\ref{clm:2} (with
$\ell=1$) implies that they are mates; if the segment has internal vertices, then every edge of the
segment is realized by a link of color $\gamma$, and Claim~\ref{clm:2} again implies that $z$ and
$z'$ are mates. Since the same argument applies in the opposite direction along $C$, $C$ contains
precisely two paired vertices, and they are mates. Because $|V(C)|=m\ge3$, one of the two segments
of $C$ between $z$ and $z'$ has at least one internal vertex. We denote this segment by
$x_1x_2\cdots x_{m'}$, where $x_1$ and $x_{m'}$ are the mates, and let $y_j$ be a link of $x_j$ and
$x_{j+1}$ of color $\gamma$ for $1\le j<m'$. We shall show that $m'=m$.

If $C$ has no paired vertex, we write $C=x_1x_2\cdots x_mx_1$ and set $m'=m$; in this case, all
$x_j$ have the same double color $\gamma$, and we let $y_j$ be a link of $x_j$ and $x_{j+1}$ of
color $\gamma$ for $1\le j\le m$ (with indices modulo $m$).

Let $O$ be defined as in (T1) or (T2) with $m'$ in place of $m$. We note three facts:
\begin{enumerate}
\item[(i)] The links $y_j$ are pairwise distinct, and each $y_j$ has only its two neighbors on $O$
as red neighbors.
\item[(ii)] All neighbors of color $\gamma$ of every red vertex of $O$ lie on $O$: each exposed
$x_j$ has $\gamma$ as its double color and thus has only its two neighbors on $O$ of color $\gamma$;
in case (T1), $y_1$ and $y_{m'-1}$ are the unique neighbors of color $\gamma$ of the paired vertices
$x_1$ and $x_{m'}$, respectively, by Claim~\ref{clm:1}(a).
\item[(iii)] No vertex of $O$ has a red neighbor outside $O$: this follows from (i) for the $y_j$,
from the fact that $x_1,x_{m'}$ are mates in case (T1), and from the fact that all other $x_j$ are
exposed.
\end{enumerate}
The only edge of $G$ induced by the $x_j$ is $x_1x_{m'}$ in case (T1), and there is none in case
(T2). Since all $y_j$ have the same color $\gamma$, they form an independent set, and by (ii) the
only edges between the $x_j$ and the $y_j$ are the edges of $O$. Consequently, $O$ is an induced
cycle in $G$.

(Rotation property) No vertex of $S$ has a neighbor of color $\gamma$ outside $O$ (by (ii) for the
red vertices, and since $\varphi$ is proper for the $y_j$), so we obtain a configuration with $|R|$
red vertices. Since $S$ is independent in the cycle, $V(O)\setminus S$ induces $|V(O)|-2|S|$ edges,
one in case (T1) and zero in case (T2), just as $R\cap V(O)$ does. By (iii) no edge joins $V(O)$ to
a red vertex outside $O$; hence the number of red edges remains unchanged, so the new configuration
is also optimal.

(Isolation property) Let $v\in V(O)$. There is an optimal configuration given by the Rotation
property in which $v$ is red and both neighbors of $v$ on $O$ have color $\gamma$. In case (T2), let
$S$ be the alternating half of $V(O)$ not containing $v$. In case (T1), the independent sets of size
$m'-1$ of the $(2m'-1)$-cycle $O$ are the images of $\{y_1,\ldots,y_{m'-1}\}$ under the rotations of
$O$ (such a set is determined by the unique edge spanned by its complement), and $x_2$ is red with
both neighbors in this set; so a suitable rotation works. In such a configuration, $v$ is exposed by
(iii). Hence the $k-2$ neighbors of $v$ outside $O$ are ordinary, have the $k-2$ colors other than
$\gamma$, one each, and are unique at $v$, so $v$ is their only red neighbor by
Observation~\ref{result:2.2}. Since all configurations obtained by the rotation property agree
outside $V(O)$, this proves the isolation property.

(Adjacency property) Let distinct vertices $u,v\in V(O)$ be red in a configuration given by the
rotation property in which $u$ is exposed. Both neighbors of $u$ on $O$ then have color $\gamma$, so
the isolation property makes every neighbor of $u$ outside $O$ unique at $u$. By
Observation~\ref{result:2.2}, none of those neighbors is adjacent to $v$. In case (T2), two distinct
vertices at even distance on $O$ are, in one of the two alternating configurations, both red and
exposed. In case (T1), let $u,v$ be nonadjacent. Then $O-\{u,v\}$ consists of two paths with $a$ and
$b$ vertices, where $a+b=2m'-3$. Exactly one of $a,b$ is odd, so the two paths have independent sets
of total size $\lceil a/2\rceil+\lceil b/2\rceil=m'-1$, whose union $S$ is independent in $O$. In
the configuration given by $S$, both $u$ and $v$ are red. Only one red edge meets $O$, so, since
they are nonadjacent, at least one of them is exposed.

It remains to treat case (T2) with $m'\ge5$ and a vertex $a\notin V(O)$ adjacent to two nonadjacent
vertices of $O$ at odd distance. By choosing the alternating configuration and renumbering, we may
assume that these vertices are $x_1$ and $y_j$ with $2\le j\le m'-1$. By the isolation property, $a$
is unique at $x_1$. We exchange $x_1$ and $a$, which gives an optimal configuration by
Observation~\ref{result:2.2}. Now $y_j$ has exactly the three red neighbors $x_j,x_{j+1},a$, which
form a star-component by Lemma~\ref{result:2.3}. If $x_{j-1}$ were still red, it would be adjacent
to $x_j$ in the new square subgraph via $y_{j-1}$; similarly, $x_{j+2}$ would be adjacent to
$x_{j+1}$ via $y_{j+1}$. Since neither vertex belongs to the star-component, both must be $x_1$, the
only vertex removed from $R$. Thus $j=2$ and $j=m'-1$, giving $m'=3$, a contradiction.

Finally, by the isolation property, every red vertex at distance at most two from one of
$x_1,\ldots,x_{m'}$ lies on $O$. So the component of $F_R$ containing $C$ has vertex set
$\{x_1,\ldots,x_{m'}\}$. Hence $V(C)=\{x_1,\ldots,x_{m'}\}$, $m'=m$, and in case (T1) the second
segment of $C$ between $x_1$ and $x_m$ is the edge $x_mx_1$. If two red vertices have distance at
least three on $O$, they have distance at least three in $G$: the cycle $O$ is induced, and the
adjacency property rules out common neighbors outside $O$, since in case (T2) their distance on $O$
is even. Therefore $F_R[V(C)]=C$, and $C$ is a component of $F_R$.
\end{proof}

\section{Triangles in \texorpdfstring{$F_R$}{F(R)}}\label{sec:triangles}
In this section, we analyze the triangles in $F_R$, which form the main obstacle to partitioning $R$
into two $2$-independent sets.
A $6$-cycle $u_0u_1\cdots u_5u_0$ of $G$ is \emph{filled} if for each $j\in\{0,1,2\}$, the vertices
$u_j$ and $u_{j+3}$ have a common neighbor outside the cycle.
We call a triangle $T$ in $F_R$ \emph{bad} if one of the following holds:
\begin{enumerate}
  \item[(1)] $T$ lies in a star-component of $F_R$;
  \item[(2)] $T$ corresponds to a bracelet of type (T1);
  \item[(3)] $T$ corresponds to a bracelet of type (T2) that is a filled $6$-cycle.
\end{enumerate}

Let $b(R)$ denote the number of bad triangles in $F_R$. We show that if $b(R)=0$, then $G$ admits a
packing $(1^{k-1},2^2)$-coloring.

\begin{lemma}\label{lem:bad-triangle}
No optimal configuration $(R,\varphi)$ has $b(R)=0$.
\end{lemma}
\begin{proof}
Suppose that $b(R)=0$. Let $S_1,\ldots,S_r$ be the nonbipartite components of $F_R$.
By Lemmas~\ref{result:2.3} and~\ref{result:2.4}, each $S_i$ is an odd cycle with a bracelet $O_i$ of
color $\gamma_i$.
Either $|V(S_i)|\ge5$, or $O_i$ is an unfilled $6$-cycle of type (T2). We use the adjacency property
of Lemma~\ref{result:2.4} in both cases.

We assign the ordinary colors and two new labels $X,Y$ on a set $U_i$ for each $i$.
If $|V(S_i)|\ge5$, let $U_i=V(O_i)$. Since $|V(O_i)|\ge9$, we can write $|V(O_i)|=3s+4t$ with
$s,t\ge0$ integers.
Around $O_i$ use the cyclic word $(\gamma_iXY)^s(\gamma_iX\gamma_iY)^t$.
Vertices assigned $\gamma_i$ are nonadjacent in the induced cycle $O_i$. Any two vertices assigned
$X$, or any two assigned $Y$, have distance at least three on $O_i$ and hence in $G$, by the
adjacency property.

Now suppose $O_i=v_0v_1\cdots v_5v_0$ is an unfilled $6$-cycle. For $j\in\{0,1,2\}$ let
$\Pi_j=\{v_j,v_{j+3}\}$.
The vertices of an opposite pair have distance at least three in $G$ precisely when they have no
common neighbor outside $O_i$.
Choose such a pair $\Pi_j$ and assign it $X$. If a second pair has distance at least three in $G$,
assign that pair $Y$, assign the remaining pair $\gamma_i$, and let $U_i=V(O_i)$.
Otherwise choose $\ell\ne j$ and a common neighbor $a_i$ of the vertices in $\Pi_\ell$ outside $O_i$.
Let $U_i=V(O_i)\cup\{a_i\}$, assign $Y$ to $a_i$, assign $\delta=\varphi(a_i)$ to $\Pi_\ell$, and
assign $\gamma_i$ to the remaining pair.
By the isolation property, $a_i$ is the only neighbor of color $\delta$ of either vertex in $\Pi_\ell$.
In all cases, the isolation property gives that the vertices assigned $\gamma_i$ have no neighbor of
color $\gamma_i$ outside $O_i$.
Thus each assignment keeps the ordinary colors proper, and the sets assigned $X$ and $Y$ are each
$2$-independent sets within $U_i$.

\begin{claim}\label{clm:separation}
Every vertex of $U_i$ is at distance at most one from $V(S_i)$ and at distance at least three from
$R\setminus V(S_i)$.
For every $v\in U_i$ there is an optimal configuration agreeing with $(R,\varphi)$ outside $U_i$ in
which $v$ is red.
\end{claim}
\begin{proof}
Every vertex of $O_i$ is red or adjacent to a red vertex of $O_i$. If $a_i$ is present, it is
adjacent to the red vertex of $\Pi_\ell$.
Thus $U_i$ is within distance one of $V(S_i)$. The isolation property gives the required separation
for $O_i$, and a rotation can make any prescribed vertex of $O_i$ red.
If $a_i$ is present, rotate so that $v_\ell$ is red. By isolation, $a_i$ is unique at $v_\ell$.
Exchange them by Observation~\ref{result:2.2}.
Now $v_{\ell+3}$ has precisely the three red neighbors $v_{\ell+2},v_{\ell+4},a_i$, with indices
taken modulo six.
By Lemma~\ref{result:2.3} they form a star-component, so $a_i$ is at distance at least three from
$R\setminus V(S_i)$. This exchange also makes $a_i$ red.
\end{proof}

For $i\ne j$, Claim~\ref{clm:separation} implies that $U_i$ is disjoint from $U_j$ and no edge joins
them. Take $v\in U_i$ and an optimal configuration $(R',\varphi')$ as in that claim with $v$ red.
Since $U_i$ is at distance at least three from $V(S_j)$, the component $S_j$ and its bracelet $O_j$
are unchanged, and the vertices of $O_j$ and $a_j$, if present, have their original red status and
colors.
Applying the distance assertion of Claim~\ref{clm:separation} to $S_j$ in $(R',\varphi')$ shows that
every vertex of $U_j$ is at distance at least three from $v$.

Apply the assignments on all the sets $U_i$, and keep the original ordinary colors outside their union.
Assign $X$ and $Y$ to the remaining red vertices according to a bipartition of $F_R-\bigcup_i V(S_i)$.
The separation of the $U_i$ makes the ordinary color classes independent. Claim~\ref{clm:separation}
and the separation of the $U_i$ ensure that the vertices assigned each of $X,Y$ are at pairwise
distance at least three in $G$.
This gives a packing $(1^{k-1},2^2)$-coloring of $G$, a contradiction.
\end{proof}

Choose an optimal configuration $(R,\varphi)$ minimizing $b(R)$. By Lemma~\ref{lem:bad-triangle},
$b(R)\ge1$. Call an exposed red vertex in a bad triangle \emph{good}.
A \emph{state} is a triple $(R,\varphi,h)$ in which $(R,\varphi)$ is optimal and $h$ is good. Our
initial state is obtained from the chosen configuration by taking an exposed vertex in any bad
triangle.
Such a vertex exists by Lemmas~\ref{result:2.3} and~\ref{result:2.4}.

\begin{figure}[htbp]
\centering
\begin{tikzpicture}[
  x=1cm, y=1cm, font=\small,
  good/.style={rectangle,draw,fill=black,inner sep=0pt,minimum size=4.5pt},
  redvertex/.style={circle,draw,fill=black,inner sep=0pt,minimum size=4.5pt},
  ordinary/.style={circle,draw,fill=white,inner sep=0pt,minimum size=5pt},
  every label/.style={font=\small,inner sep=1.4pt}]
  \begin{scope}
    \node[good,label=above:$h$] (h) at (0,1.25) {};
    \node[ordinary,label=right:$z$] (z) at (0,0.50) {};
    \node[redvertex,label=left:$p$] (p) at (-0.55,-0.05) {};
    \node[redvertex,label=right:$q$] (q) at (0.55,-0.05) {};
    \draw (h)--(z)--(p) (z)--(q);
    \node at (0,-0.43) {(S)};
  \end{scope}
  \begin{scope}[xshift=3.15cm]
    \node[good,label=above:$h$] (h) at (0,1.25) {};
    \node[ordinary,label=left:$f$] (f) at (-0.88,0.60) {};
    \node[ordinary,label=right:$g$] (g) at (0.88,0.60) {};
    \node[redvertex,label=left:$p$] (p) at (-0.55,-0.07) {};
    \node[redvertex,label=right:$q$] (q) at (0.55,-0.07) {};
    \draw (h)--(f)--(p)--(q)--(g)--(h);
    \node at (0,-0.43) {(P)};
  \end{scope}
  \begin{scope}[xshift=6.3cm]
    \node[good,label=above:$h$] (h) at (0,1.25) {};
    \node[ordinary,label=left:$f$] (f) at (-0.66,0.92) {};
    \node[ordinary,label=right:$g$] (g) at (0.66,0.92) {};
    \node[redvertex,label=left:$p$] (p) at (-0.66,0.25) {};
    \node[redvertex,label=right:$q$] (q) at (0.66,0.25) {};
    \node[ordinary,label=right:$s$] (s) at (0,-0.08) {};
    \draw (h)--(f)--(p)--(s)--(q)--(g)--(h);
    \node at (0,-0.43) {(H)};
  \end{scope}
\end{tikzpicture}
\caption{The three forms of the component containing a good vertex $h$ (square). Filled circles
represent the other red vertices. In (S), only three of the red neighbors of the center $z$ are
shown. In (P) and (H), the open circles have the bracelet color.}\label{fig:forms}
\end{figure}
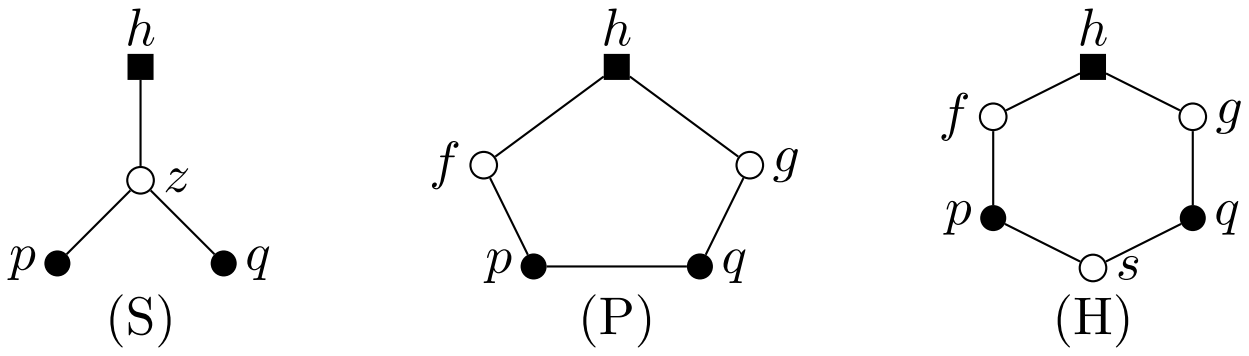

\begin{observation}\label{obs:forms}
In every state $(R,\varphi,h)$, the component of $F_R$ containing $h$ has one of the following forms
(Figure~\ref{fig:forms}).
\begin{enumerate}
  \item[(S)] A star-component with center $z$.
  \item[(P)] A triangle $hpq$ with a bracelet $pfhgqp$ of type (T1), where $p,q$ are mates.
  \item[(H)] A triangle $hpq$ with a filled bracelet $hfpsqgh$ of type (T2).
\end{enumerate}
\end{observation}

In types (P) and (H), call the two neighbors $f,g$ of $h$ the \emph{carriers} of $h$. They have the
color of the bracelet.

\section{Deal with bad triangles}\label{sec:4}

\subsection{Moving a good vertex}

For a state $\sigma=(R,\varphi,h)$, let $M=R\setminus\{h\}$. Since $h$ is exposed, $h\notin N[M]$.
Let $U$ be the component of $G-N[M]$ containing $h$, and let
\[
Z=\{z\in V(G):|N(z)\cap M|\ge2\}.
\]
We start from the state chosen in Section~\ref{sec:triangles} and consider the states obtained in
the constructions below. A \emph{step} exchanges the current good vertex $h$ with a neighbor in $U$
that is unique at $h$. In type (S) we may first recolor its center. By Observation~\ref{result:2.2},
the new red vertex is exposed and the configuration is optimal. A step fixes $M$, so the bad
triangles avoiding the moving vertex are unchanged. In the initial configuration, deleting $h$ from $R$ removes at least one
bad triangle. Thus $M=R\setminus\{h\}$ contains fewer than $b(R)$ bad
triangles. Since a step leaves $M$ unchanged and $b(R)$ was chosen
minimum, the new red vertex must also lie in a bad triangle. A \emph{walk} is a sequence of steps. It preserves $M$, $U$ and $Z$,
and changes colors only in $U$ and at centers in $Z$.

\begin{lemma}\label{result:4.1}
Suppose $u\in V(U)$ is the good vertex of a state with remaining red set $M$. Then one of the
following holds.
\begin{itemize}
\item In type (S), $d_U(u)=k-1$ and the center of $u$ is its only neighbor outside $U$. This center
lies in $Z$.
\item In types (P) and (H), $d_U(u)=k-2$ and the carriers of $u$ are its two neighbors outside $U$.
They have the same color and lie outside $Z$.
\end{itemize}
\end{lemma}

\begin{proof}
In type (S), each of the $k-1$ neighbors of $u$ other than its center has no red neighbor other than
$u$ by Lemma~\ref{result:2.3}. Hence these neighbors are in $U$, while the center has at least two
neighbors in $M$. In types (P) and (H), each of the $k-2$ neighbors of $u$ outside its bracelet has
no red neighbor other than $u$ by the isolation property. These neighbors are in $U$, while each
carrier has exactly one neighbor in $M$ and has the bracelet color.
\end{proof}

Every neighbor of the good vertex in $U$ can be used for the next step. In type (S) this follows
from Lemma~\ref{result:2.3}, and in types (P) and (H) it follows from the isolation property.
Following a path in $U$ therefore gives a walk to any prescribed vertex of $U$.

Let $\psi$ be the restriction of $\varphi$ to $V(G)\setminus(M\cup V(U)\cup Z)$. It agrees with the
coloring of every state obtained by a walk from $(R,\varphi,h)$. For $u\in V(U)$, no neighbor of $u$
is in $M$ by the definition of $U$. Define the list of $u$
\[
L(u)=A\setminus\psi\bigl(N(u)\setminus(V(U)\cup Z)\bigr).
\]
By taking a walk to $u$ and applying Lemma~\ref{result:4.1}, we get $|L(u)|=d_U(u)\in\{k-2,k-1\}$.
In any state obtained by a walk, each ordinary vertex of $U$ has its color in its list, since $\psi$
is unchanged on $V(G)\setminus(M\cup V(U)\cup Z)$.

\begin{lemma}\label{result:4.2}
$U$ has no proper coloring from the lists $L$.
\end{lemma}
\begin{proof}
Suppose there is such a coloring. Use it on $U$ and use $\psi$ on $V(G)\setminus(M\cup V(U)\cup Z)$.
The definition of $L$ ensures that edges between the two sets are properly colored. Each vertex of
$Z$ has at most $k-2$ neighbors outside $M$, so we can color $Z$ greedily from $A$. This gives a
proper coloring $\varphi'$ of $G-M$. Thus $(M,\varphi')$ is a configuration with $|R|-1$ red
vertices, contrary to the minimality of $|R|$.
\end{proof}

\begin{theorem}[{Borodin~\cite{borodin}; Erd\H{o}s, Rubin and Taylor~\cite{ert}}]\label{result:4.3}
If a connected graph $H$ has a block that is neither complete nor an odd cycle, then $H$ has a
proper coloring from any lists $L'(v)$ satisfying $|L'(v)|\ge d_H(v)$ for every $v\in V(H)$.
\end{theorem}

By Lemma~\ref{result:4.2} and Theorem~\ref{result:4.3}, every block of $U$ is complete or an odd
cycle. An \emph{end block} of $U$ is one containing at most one cut vertex of $U$, and an
\emph{inner vertex} of an end block is a vertex of that block which is not a cut vertex of $U$. For
an end block $B$, each inner vertex $v$ satisfies $d_B(v)=d_U(v)\in\{k-2,k-1\}$, so $B$ is $K_k$,
$K_{k-1}$, or, when $k=4$, an odd cycle. If $B$ is $K_k$, then $U=B$. Otherwise $B$ is 2-connected,
every vertex has degree $k-2$ in $B$, and $B$ has at least two inner vertices.

\begin{lemma}\label{result:4.4}
Suppose $U\not\cong K_k$ and let $B$ be an end block of $U$. There is a color $c$ such that
$L(v)=A\setminus\{c\}$ for every inner vertex $v$ of $B$. The two neighbors outside $U$ of each
inner vertex have color $c$ in every state obtained by a walk. If $B$ contains a cut vertex $w$ of
$U$, then $d_U(w)=k-1$, and the unique neighbor $t$ of $w$ in $U-V(B)$ has color $c$ in every state
obtained by a walk whose good vertex is an inner vertex of $B$.
\end{lemma}
\begin{proof}
If $w$ exists, then it has $k-2$ neighbors in $B$ and exactly one neighbor $t$ outside $B$ in $U$
since $d_U(w)\in\{k-1,k-2\}$. Furthermore $L(w)=A$. Take a walk to an inner vertex of $B$ and let
$\varphi'$ be the resulting coloring. It colors $U-V(B)$ from the lists $L$. For inner vertices on
$B$ keep the lists $L$, and assign $w$ the list $A\setminus\{\varphi'(t)\}$ if $w$ exists. Each list
on $B$ has size $k-2=d_B(v)$. If these lists are not all equal, some adjacent vertices $u,v$ have
different lists. Color $u$ with a color in its list but outside the list of $v$. Then color $B-u$
greedily in order of nonincreasing distance from $v$ in $B-u$, which is connected. Each vertex other
than $v$ has an uncolored neighbor when it is colored, and at $v$ the color of $u$ leaves a color
available. This extends $\varphi'$ to a proper coloring of $U$ from $L$, contrary to
Lemma~\ref{result:4.2}. Consequently, all lists on $B$ equal $A\setminus\{c\}$, where $c$ is
determined by the lists at the inner vertices. This gives $\varphi'(t)=c$ when $w$ exists. For an
inner vertex $v$, take a walk to $v$. By Lemma~\ref{result:4.1}, its two neighbors outside $U$ are
its carriers. By the definition of $L(v)$, both carriers have color $c$.
\end{proof}

\begin{lemma}\label{result:4.5}
Suppose $U\not\cong K_k$ and $z$ is an inner vertex of an end block $B$ of $U$. In every state with
remaining red set $M$ and good vertex $z$, the component of $F_R$ containing $z$ has type (P).
\end{lemma}
\begin{proof}
Since $d_U(z)=k-2$, the type is (P) or (H) by Lemma~\ref{result:4.1}. In both cases the carriers are
exactly the two neighbors of $z$ outside $U$.

Suppose to the contrary that the bracelet is the filled 6-cycle $O=zfpsqgz$, whose color $c$ is
obtained from Lemma~\ref{result:4.4}, where $p,q\in M$. The vertices $z,s$ have a common neighbor
$w$ outside $O$. Since $z$ is an inner vertex of $B$ and its only neighbors outside $U$ are $f,g$,
we have $w\in V(B)$. As $s\in Z$, a walk to $w$ and Lemma~\ref{result:4.1} show that $w$ has type
(S) with center $s$. Thus $d_U(w)=k-1$ and $w$ is the cut vertex of $U$ in $B$. Any other neighbor
of $s$ in $B$ would likewise be a cut vertex, so $w$ is the only one. In the state with good vertex
$z$, all ordinary neighbors of $B-z$ outside $B$ have color $c$. This follows from
Lemma~\ref{result:4.4} for the carriers and for $t$, and $s$ has the bracelet color $c$. We may
therefore permute the $k-2\ge2$ colors other than $c$ on $B-z$ so that $w$ changes color. The
configuration remains optimal and the colored bracelet is unchanged.

Before the permutation, each color other than $c$ appeared exactly once among the neighbors of $s$
outside $O$, by the isolation property. Only $w$ changed color among these neighbors. The former
color of $w$ is now missing, contrary to the isolation property for the new optimal configuration.
\end{proof}

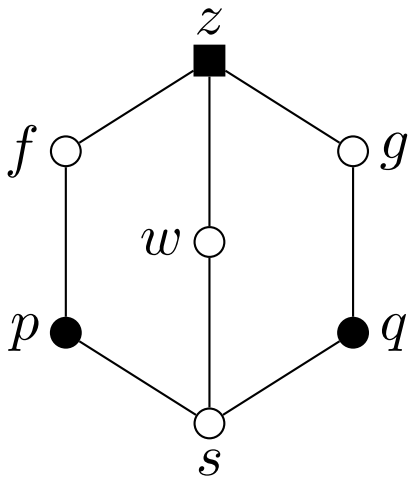
\begin{figure}[htbp]
\centering
\begin{tikzpicture}[
  vertex/.style={circle,draw,fill=white,inner sep=0pt,minimum size=5.6pt},
  redvertex/.style={vertex,fill=black},
  goodvertex/.style={rectangle,draw,fill=black,inner sep=0pt,minimum size=5.6pt},
  every label/.style={inner sep=1.8pt}]
  \node[goodvertex,label=above:$z$] (z) at (0,1.20) {};
  \node[vertex,label=left:$f$] (f) at (-.95,.60) {};
  \node[redvertex,label=left:$p$] (p) at (-.95,-.60) {};
  \node[vertex,label=below:$s$] (s) at (0,-1.20) {};
  \node[redvertex,label=right:$q$] (q) at (.95,-.60) {};
  \node[vertex,label=right:$g$] (g) at (.95,.60) {};
  \node[vertex,label=left:$w$] (w) at (0,0) {};
  \draw (z)--(f)--(p)--(s)--(q)--(g)--(z);
  \draw (z)--(w)--(s);
\end{tikzpicture}
\caption{The filled hexagon excluded in Lemma~\ref{result:4.5}.}
\label{fig:hexagon}
\end{figure}

\begin{lemma}\label{result:4.6}
There is a state whose component $U$ is not $K_k$.
\end{lemma}
\begin{proof}
For a vertex $v$ of a $k$-clique with vertex set $K$, let $e_K(v)$ denote the unique neighbor of $v$
outside $K$. Let $\mathcal K$ be the family of all $k$-clique vertex sets $K$ for which no $e_K(v)$
belongs to a $k$-clique. Distinct members $K,K'$ are disjoint: if $v\in K\cap K'$, then $e_K(v)\in
K'$ since the vertex in $K'$ not in $K$ is a neighbor of $v$. Moreover, if $U\cong K_k$ in a state,
then $V(U)\in\mathcal K$. Indeed, for any $v\in V(U)$, take a walk to $v$. As $d_U(v)=k-1$, its
center is $e_{V(U)}(v)$ by Lemma~\ref{result:4.1}. By Lemma~\ref{result:2.3}, three of the center's
neighbors are pairwise nonadjacent, so no $k-1$ of its neighbors form a clique.

For any $\mathcal S\subseteq\mathcal K$, the $k|\mathcal S|$ edges $ve_K(v)$ ($K\in\mathcal S$,
$v\in K$) are pairwise distinct, and at most $k$ of them are incident with each vertex outside
$\bigcup_{K\in\mathcal S}K$. By Hall's theorem~\cite{hall}, we can choose a vertex $v_K\in K$ for
each $K\in\mathcal K$ such that the vertices $z_K=e_K(v_K)$ are pairwise distinct.

Start with an initial state $\sigma_0=(R_0,\varphi_0,h_0)$, whose existence was shown in
Section~\ref{sec:triangles}.
For each stage $i\ge0$ with state $\sigma_i=(R_i,\varphi_i,h_i)$, write $M_i=R_i\setminus\{h_i\}$
and let $U_i$ be the component of $G-N[M_i]$ containing $h_i$. As long as $U_i\cong K_k$, let
$K^i=V(U_i)$ and take a walk to $v_{K^i}$. By Lemma~\ref{result:4.1}, $v_{K^i}$ has type (S) with
center $z_{K^i}$. Choose a neighbor $p_{i+1}$ of $z_{K^i}$ in $M_i$ as the new good vertex. This
gives $M_{i+1}=(M_i\setminus\{p_{i+1}\})\cup\{v_{K^i}\}$. Deleting either $p_{i+1}$ or $v_{K^i}$
from the star-component leaves the same number of bad triangles, and all other components are
unchanged. Thus the number of bad triangles avoiding the good vertex is unchanged. If $U_{i+1}\cong
K_k$, we enter $K^{i+1}$ via $p_{i+1}\in M_i\cap K^{i+1}$.

Since $K^i\cap M_i=\varnothing$, consecutive cliques are distinct. Suppose $K^{i+1}=K^j$ is the
first repetition. Then $j\le i-1$ and $K^0,\ldots,K^i$ are pairwise disjoint. As $K^j\cap
M_j=\varnothing$, the only vertex of $K^j$ that can enter the remaining red set between stages $j$
and $i$ is $v_{K^j}$. Thus $p_{i+1}\in M_i\cap K^j$ gives $p_{i+1}=v_{K^j}$. The center $z_{K^i}$
lies outside all $k$-cliques and is adjacent to $v_{K^j}$, so $z_{K^i}=e_{K^j}(v_{K^j})=z_{K^j}$, a
contradiction. Since $\mathcal K$ is finite, some stage $i$ satisfies $U_i\not\cong K_k$.
\end{proof}

\subsection{Rotating pentagons}
Consider a state $\sigma=(R,\varphi,h)$ whose component $U$ is not isomorphic to $K_k$, and let
$M=R\setminus\{h\}$.
Let $B$ be an end block of $U$ and let $c$ be the color given by Lemma~\ref{result:4.4}.
If $B$ contains a cut vertex $w$ of $U$, then $d_U(w)=k-1$ by Lemma~\ref{result:4.4}.
Since $G$ is $k$-regular, $w$ has a unique neighbor outside $U$. Denote it by $s$.
For each inner vertex $y$ of $B$, take a walk to a state with good vertex $y$.
By Lemma~\ref{result:4.5}, its bracelet is a pentagon $p_y f_y y g_y q_y p_y$.
The mates $p_y,q_y$ form a component $P_y=\{p_y,q_y\}$ of $G^2[M]$.
The carriers $f_y,g_y$ are the two neighbors of $y$ outside $U$ and have color $c$ after every walk
from $\sigma$, by Lemma~\ref{result:4.4}.

\begin{lemma}\label{lem:carriers}
For each inner vertex $y$ of $B$,
\[
 N(f_y)\cap N(g_y)=\{y\},\qquad
 N(f_y)\cap V(U)=N(g_y)\cap V(U)=\{y\}.
\]
If $y,y'$ are distinct inner vertices of $B$, then $P_y\ne P_{y'}$.
\end{lemma}
\begin{proof}
Since the bracelet is induced, the adjacency property implies that $y$ is the unique common neighbor
of $f_y$ and $g_y$ in $G$.

Let $z\in V(U)$ be adjacent to $f_y$, and take a state reached by a walk with $z$ as its good vertex.
As $f_y$ has only one neighbor $p_y$ in $M$, $z$ does not have type (S) and $f_y$ is a carrier of $z$.
Hence the bad triangle of $z$ contains $p_y$. Since $p_y$ and $q_y$ are mates, this bad triangle
must be formed by $z,p_y,q_y$.
The other carrier of $z$ has color $c$ and is adjacent to $q_y$.
Since $q_y$ is paired, its only neighbor of color $c$ is $g_y$.
Thus $z\in N(f_y)\cap N(g_y)=\{y\}$. Interchanging $f_y$ and $g_y$ gives the other equality.

If $P_y=P_{y'}$, then $\{f_y,g_y\}=\{f_{y'},g_{y'}\}$, since these are the neighbors of color $c$ of
the paired vertices.
In particular $y'\in N(f_y)\cap V(U)=\{y\}$.
\end{proof}

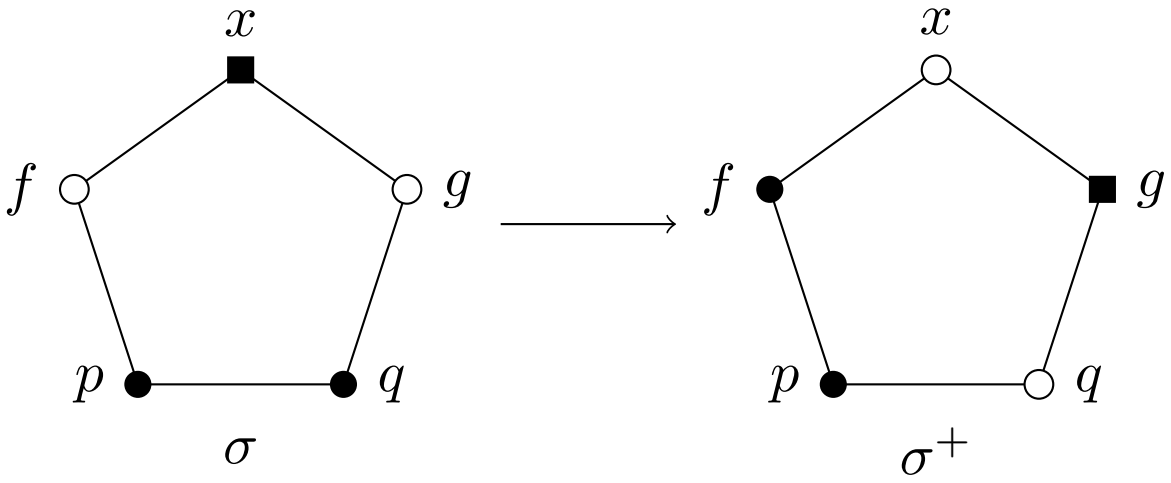
\begin{figure}[htbp]
\centering
\begin{tikzpicture}[x=1cm,y=1cm,
    redv/.style={circle,draw,fill=black,inner sep=0pt,minimum size=4.7pt},
    ordv/.style={circle,draw,fill=white,inner sep=0pt,minimum size=5.4pt},
    goodv/.style={rectangle,draw,fill=black,inner sep=0pt,minimum size=4.7pt}]
  \foreach \shiftx/\sx/\sf/\sg/\sp/\sq/\sig in
    {0/goodv/ordv/ordv/redv/redv/{\sigma},4.6/ordv/redv/goodv/redv/ordv/{\sigma^+}}{
    \begin{scope}[xshift=\shiftx cm]
      \coordinate (x) at (0,1.15);
      \coordinate (f) at (-1.1,0.36);
      \coordinate (g) at (1.1,0.36);
      \coordinate (p) at (-0.68,-0.93);
      \coordinate (q) at (0.68,-0.93);
      \draw (x)--(f)--(p)--(q)--(g)--cycle;
      \node[\sx,label=above:$x$] at (x) {};
      \node[\sf,label=left:$f$] at (f) {};
      \node[\sg,label=right:$g$] at (g) {};
      \node[\sp,label=left:$p$] at (p) {};
      \node[\sq,label=right:$q$] at (q) {};
      \node at (0,-1.37) {$\sig$};
    \end{scope}
  }
  \draw[->] (1.72,0.13)--(2.88,0.13);
\end{tikzpicture}
\caption{A rotation of $pfxgqp$. Squares represent good vertices, filled circles represent the other
red vertices, and open circles have color $c$.}
\label{fig:rotation}
\end{figure}

Suppose the good vertex $x$ of $\sigma$ is an inner vertex of $B$ and write its bracelet as
$pfxgqp$, where $p=p_x$, $q=q_x$, $f=f_x$, and $g=g_x$.
The \emph{rotation} of $\sigma$ makes $p,f,g$ red and gives $x,q$ color $c$, with $g$ as the good
vertex of the new state $\sigma^+=(R^+,\varphi^+,g)$ (Figure~\ref{fig:rotation}).
This change gives an optimal configuration by the rotation property of Lemma~\ref{result:2.4}, and
$g$ is exposed.
The set $M^+=(M\setminus\{q\})\cup\{f\}$ is obtained by replacing $\{p,q\}$ with $\{p,f\}$, which is
a component of $G^2[M^+]$ by the isolation property.
Thus the number of bad triangles avoiding $g$ is the same as the number that avoided $x$.
The new good vertex $g$ has type (P) with the same bracelet, so it has degree $k-2$ in its component
by Lemma~\ref{result:4.1}.

Fix a state $\sigma_0$ with $U_0\not\cong K_k$. In the rest of this section we consider states
reached from $\sigma_0$ by walks and rotations.
Let $I$ be the set of exposed red vertices of $\sigma_0$ other than its good vertex.
Equivalently, $I$ is the set of isolated vertices of $G[M_0]$, where $M_0$ is the remaining red set
of $\sigma_0$.
A walk preserves $M$, and a rotation replaces one two-vertex component of $G^2[M]$ by another adjacent pair.
Thus $I$ is the set of exposed red vertices other than the good vertex in every such state.
A rotation changes colors only on its bracelet.

To begin our process, we record some items for a single rotation.

\paragraph{Records.} For a rotation at $x$ in an end block $B$, record the following items.
\begin{itemize}
  \item $B$ and the color $c$ given by Lemma~\ref{result:4.4};
  \item the vertices $x,g$, and an inner neighbor $e$ of $x$ in $B$. Such a neighbor $e$ exists
  because $x$ has $k-2\ge2$ neighbors in $B$ and at most one is a cut vertex of $U$;
  \item the set $H=V(U)\setminus\{x\}$;
  \item the pairs $P^+=\{p,f\}$ and $P_y$ for every inner vertex $y\ne x$ of $B$.
\end{itemize}
We use three facts about the record.
\begin{itemize}
  \item[(Q1)] $H$ is nonempty and connected, and $H\cap N[M^+]=\varnothing$.
  \item[(Q2)] If $M'$ contains $P_e\cup P^+$, then $e$ has at most $k-3$ neighbors in $G-N[M']$.
  \item[(Q3)] In $\sigma^+$, the vertex $x$ and the carriers of the inner vertices $y\ne x$ of $B$
  have color $c$. If $s$ exists, it has at least two neighbors in $I$.
\end{itemize}
For (Q1), since $x$ is an inner vertex of $B$, deleting $x$ leaves $U$ connected.
Moreover, $f$ is the only new vertex in $M^+$, and by Lemma~\ref{lem:carriers} it has no neighbor in $H$.
For (Q2), the three distinct neighbors $f_e,g_e,x$ of $e$ lie in $N[M']$, since $f_e,g_e$ are
adjacent to vertices of $P_e$ and $x$ is adjacent to $f\in P^+$.
For (Q3), the carriers belonging to distinct pairs are distinct by Lemma~\ref{lem:carriers}.
The rotation gives $x$ color $c$ and leaves the other carriers unchanged.
If $s$ exists, take a state reached by a walk with good vertex $w$.
Since $d_U(w)=k-1$, Lemma~\ref{result:4.1} implies that $w$ has type (S) and $s$ is the center of $w$.
It has at least two neighbors in $M$, and they are exposed by Lemma~\ref{result:2.3}, so they belong to $I$.

A record is \emph{intact} in a new state $(R',\varphi',h')$ with $M'=R'\setminus\{h'\}$ if the
following hold.
\begin{itemize}
  \item[(I1)] The recorded pairs are red pairs in $M'$.
  \item[(I2)] $H\cap N[M']=\varnothing$.
  \item[(I3)] For each recorded pair $P$, every vertex of $N(P)$ is ordinary and has its color from
  $\sigma^+$.
\end{itemize}
A record is intact in the state $\sigma^+$ that creates it, by (Q1) and Lemma~\ref{lem:carriers}.

\begin{lemma}\label{lem:record}
Suppose the record for the rotation at $x$ is intact in a state with set $M'$ and component $U'$.
\begin{itemize}
\item[(a)] $H\cap V(U')=\varnothing$.
\item[(b)] The record is intact after every walk from the state.
\item[(c)] Suppose that $U'\not\cong K_k$ and the good vertex $x'$ is an inner vertex of an end
block of $U'$. If the red pair in $M'$ of the bracelet corresponding to $x'$ is not already
recorded, then a rotation at $x'$ preserves the record.
\end{itemize}
\end{lemma}
\begin{proof}
For (a), the set $H$ is connected, contains $e$, and lies in $G-N[M']$. If $H$ meets $U'$, then it
lies in $U'$.
By (Q2) and (I1), $d_{U'}(e)\le k-3$, contradicting Lemma~\ref{result:4.1}.

For (b), a walk fixes $M'$ and changes colors only in $U'$ and at star centers.
No vertex of $U'$ has a neighbor in $M'$, and every red neighbor of a center is exposed by
Lemma~\ref{result:2.3}.
Thus (I1)--(I3) persist.

For (c), write $O'=p'f'x'g'q'p'$ for the bracelet of the good vertex $x'$.
The rotation replaces $q'$ by $f'$ in $M'$ and leaves the recorded pairs in $M'$ intact, since
distinct red pairs are disjoint and $\{p',q'\}$ is not recorded.
By the isolation property, no vertex whose color changes is adjacent to a recorded pair. This gives
(I1) and (I3).

To prove (I2), note that $f',g'\in N(M')$, so neither lies in $H$ as $H\cap N[M']=\varnothing$.
Suppose $H$ contains a neighbor of $f'$ or $g'$. The only common neighbor of $f',g'$ is $x'$ by
Lemma~\ref{lem:carriers}, and $x'\notin H$ by (a).
Take a shortest path in $G[H]$ from $e$ to a vertex $\ell$ adjacent to $f'$ or $g'$.
The vertex $\ell$ is adjacent to exactly one of these two vertices and no earlier vertex of the path
is adjacent to either.

If $\ell$ is adjacent to $g'$, use the rotation with good vertex $g'$ and set
$M''=(M'\setminus\{q'\})\cup\{f'\}$.
If $\ell$ is adjacent to $f'$, use the rotation in the other direction, with good vertex $f'$ and
set $M''=(M'\setminus\{p'\})\cup\{g'\}$.
In both cases the new vertex of $M''$ has no neighbor on the path.
Thus the path remains in $G-N[M'']$ and $\ell$ is adjacent to the good vertex.
Its component contains $e$, but $e$ has at most $k-3$ neighbors there by (Q2), since $M''$ contains
$P_e\cup P^+$.
This contradicts Lemma~\ref{result:4.1} and proves (I2).
\end{proof}

\begin{lemma}\label{lem:recorded-pair}
Suppose the record for the rotation at $x$ is intact in a state $\sigma'$ with set $M'$ whose good
vertex $y^*$ has type (P). Let $P^*$ be the pair in $M'$ of its bad triangle. Then $P^*\ne P_y$ for
every inner vertex $y\ne x$ of $B$. If $P^*=P^+$, then $y^*=g$.
\end{lemma}

\begin{proof}
Let $U'$ be the component of $\sigma'$ and write $O^*=\pi\kappa y^*\kappa'\pi'\pi$ for the bracelet
of $y^*$, of color $d$, with $P^*=\{\pi,\pi'\}$. By Lemma~\ref{lem:record}(a), $y^*\notin H$. By
(I3) and (Q3), the neighbors of color $c$ of $p_y,q_y$ are $f_y,g_y$ for every inner vertex $y\ne x$
of $B$, and the neighbors of color $c$ of $p,f$ are $q,x$, respectively. Let $D=V(B)\setminus\{x\}$.
This is a connected subset of $H$.

If $P^*=P_y$ and $d=c$, then Lemma~\ref{lem:carriers} gives $y^*=y\in H$, contradicting $H\cap
V(U')=\varnothing$. If $P^*=P^+$ and $d=c$, then the adjacency property of the recorded bracelet
$pfxgqp$ gives $N(q)\cap N(x)=\{g\}$, and hence $y^*=g$.

Assume now that $d\ne c$. We first prove that
\begin{equation}\label{eq:separation}
V(O^*)\cap N[D]=\varnothing.
\end{equation}
The set $N[D]$ is contained in $H$ together with $x$, the carriers of the inner vertices of $B$
other than $x$, and $s$ if it exists. Indeed, each inner vertex has only its two carriers outside
$U$, and $w$, if present, has only $s$ outside $U$. The vertices of $O^*$ other than $y^*$ lie in
$N[M']$, so by (I2) and Lemma~\ref{lem:record}(a), no vertex of $O^*$ lies in $H$. The vertex $x$
and the listed carriers are ordinary neighbors of recorded pairs by (I1). By (I3) and (Q3) they have
color $c\ne d$, so they do not lie on $O^*$. If $s$ exists, it has a neighbor in $I$ by (Q3). The
vertices of $I$ are in $M'\setminus P^*$ because $P^*$ is a red pair. The isolation property places
$O^*$ at distance at least three from $M'\setminus P^*$, so $s$ is not on $O^*$. This
proves~\eqref{eq:separation}.

Suppose that $P^*=P_y$ and $d\ne c$, with $\pi=p_y$ and $\pi'=q_y$. On $O^*$, make $p_y,y^*,\kappa'$
red and give $\kappa,q_y$ color $d$. This is optimal by the rotation property. The vertex $p_y$ is
now exposed and its neighbor $f_y$ is unique at it. Exchange $p_y$ and $f_y$. By
Observation~\ref{result:2.2}, the resulting configuration is optimal and $f_y$ is exposed. The new
set $M_2=(M'\setminus P_y)\cup\{y^*,\kappa'\}$ replaces one two-vertex component of $G^2[M']$ by
another. The number of bad triangles avoiding the moving vertex is unchanged, so the resulting state
has good vertex $f_y$. The exposed vertices in $M_2$ are still precisely those in $I$. Call the
component of this state $U_2$. By~\eqref{eq:separation} and (I2), $D\cap N[M_2]=\varnothing$. Since
$D$ is connected and contains the neighbor $y$ of $f_y$, we have $D\subseteq V(U_2)$. Choose a
neighbor $v$ of $x$ in $B$ other than $y$, using $d_B(x)=k-2\ge2$. If $v$ is inner, $P_v$ and $P^+$
remain in $M_2$. The three neighbors $f_v,g_v,x$ of $v$ lie in $N(M_2)$, so $d_{U_2}(v)\le k-3$,
contrary to Lemma~\ref{result:4.1}. If $v=w$, take a walk to a state with good vertex $w$. By (Q3),
$s$ is adjacent to $w$ and to at least two vertices of $I\subseteq M_2$, so $s$ is a center. Since
$x$ is a neighbor of $w$ other than $s$, Lemma~\ref{result:2.3} gives that $w$ is the only red
neighbor of $x$. But $x$ is also adjacent to $f\in P^+\subseteq M_2$. This rules out $P^*=P_y$ when
$d\ne c$.

Finally, suppose $P^*=P^+$ and $d\ne c$, with $\pi=p$ and $\pi'=f$. On $O^*$, make $f,\kappa,y^*$
red and give $p,\kappa'$ color $d$. The resulting configuration is optimal, $f$ is exposed, and $x$
is unique at $f$. Exchange $f$ and $x$. As above, $M_2=(M'\setminus P^+)\cup\{\kappa,y^*\}$ again
replaces one two-vertex component by another. This gives a state with good vertex $x$ and with the
same set $I$ of other exposed red vertices. Before the exchange $f$ is the only red neighbor of $x$,
so $g$ is ordinary both before and after the exchange. The neighbors of $x$ are $f$, $g$, and its
neighbors in $B$, which lie in $D$. After the exchange $f$ has no red neighbor other than $x$. The
vertices of $D$ have no red neighbor other than possibly $x$, by~\eqref{eq:separation} and (I2).
Hence every other red vertex at distance at most two from $x$ is a neighbor of $g$. Since $x$
belongs to a bad triangle, $g$ has at least two red neighbors besides $x$ and is a center. By
Lemma~\ref{result:2.3} these neighbors are exposed, so they belong to $I$. But $g$ was exposed in
$\sigma^+$, in which all vertices of $I$ were red, a contradiction.

\end{proof}

\begin{proof}[Proof of Theorem~\ref{thm:main}]
Starting from $\sigma_0$, we inductively construct an infinite sequence of states
$\sigma_1,\sigma_2,\ldots$ and records $\rho_1,\rho_2,\ldots$ such that for each $i\ge1$:
\begin{enumerate}
\item[(i)] $\sigma_i$ is obtained from $\sigma_{i-1}$ by a walk to an inner vertex $x_i$ of an end
block of $U_{i-1}$ followed by a rotation at $x_i$, and $g_i$ is the resulting good vertex of
$\sigma_i$,
\item[(ii)] $\rho_i$ is the record created by this rotation, with $H_i=V(U_{i-1})\setminus\{x_i\}$;
\item[(iii)] all records $\rho_1,\ldots,\rho_i$ are intact in $\sigma_i$.
\end{enumerate}

For the inductive step, let $i\ge1$ and assume that $\sigma_{i-1}$ (and $\rho_1,\ldots,\rho_{i-1}$
when $i\ge2$) has been constructed, where $U_{i-1}$ denotes the component corresponding to
$\sigma_{i-1}$. We first verify that $U_{i-1}\not\cong K_k$. For $i=1$, this holds by our choice of
$\sigma_0$. For $i\ge2$, the good vertex $g_{i-1}$ of $\sigma_{i-1}$ was produced by a rotation and
thus has degree $k-2$ in $U_{i-1}$ (by Lemma~\ref{result:4.1}), which implies $U_{i-1}\not\cong
K_k$.

Since $U_{i-1}\not\cong K_k$, every end block of $U_{i-1}$ has at least two inner vertices. Choose
an end block $B_i$ of $U_{i-1}$ and select an inner vertex $x_i$ of $B_i$ such that $x_i\ne g_{i-1}$
when $i\ge2$. By Lemma~\ref{result:4.1}, there is a walk in $U_{i-1}$ from $\sigma_{i-1}$ to a state
$\tau_i$ with good vertex $x_i$. Note that $\tau_i$ has the same component $U_{i-1}$, and by
Lemma~\ref{lem:record}(b), all earlier records $\rho_1,\ldots,\rho_{i-1}$ remain intact in $\tau_i$.
Since $x_i$ is an inner vertex of the end block $B_i$, Lemma~\ref{result:4.5} implies that $x_i$ has
type (P) in $\tau_i$.

We next show that the red pair associated with the bracelet of $x_i$ in $\tau_i$ is not recorded in
any $\rho_j$ with $1\le j<i$. Suppose otherwise that it is recorded in $\rho_j$ for some $j<i$.
Since $\rho_j$ is intact in $\tau_i$, Lemma~\ref{lem:recorded-pair} yields $x_i=g_j$. If $j=i-1$,
this directly contradicts our choice that $x_i\ne g_{i-1}$. If $j<i-1$, then $g_j\in
V(U_j)\setminus\{x_{j+1}\}=H_{j+1}$ by our choice of $x_{j+1}\ne g_j$. Since $\rho_{j+1}$ is intact
in $\sigma_{i-1}$, Lemma~\ref{lem:record}(a) gives $H_{j+1}\cap V(U_{i-1})=\varnothing$. Therefore,
$x_i\in V(B_i)\subseteq V(U_{i-1})$, whereas $g_j\notin V(U_{i-1})$. Hence $x_i\ne g_j$, again a
contradiction.

Consequently, we may perform a rotation at $x_i$ in $\tau_i$ to obtain the next state $\sigma_i$
(with good vertex $g_i$) and create the new record $\rho_i$ recording
$H_i=V(U_{i-1})\setminus\{x_i\}$. By Lemma~\ref{lem:record}(c), all earlier records
$\rho_1,\ldots,\rho_{i-1}$ remain intact in $\sigma_i$, and $\rho_i$ is intact in $\sigma_i$ by
definition. This completes the inductive construction.

Finally, for every $i\ge1$, the set $H_i=V(U_{i-1})\setminus\{x_i\}$ is a nonempty subset of
$V(U_{i-1})$ (as $B_i$ contains at least two inner vertices). Moreover, for any $1\le j<i$, since
$\rho_j$ is intact in $\sigma_{i-1}$, Lemma~\ref{lem:record}(a) ensures that $H_j\cap
V(U_{i-1})=\varnothing$, and hence $H_j\cap H_i=\varnothing$. Thus $H_1,H_2,\ldots$ form an infinite
sequence of pairwise disjoint nonempty subsets of the finite vertex set $V(G)$, a contradiction.
\end{proof}

\noindent\textbf{Acknowledgements:}
This work was supported by the National Key Research and Development Program of China (2023YFA1010203), the National Natural Science Foundation of China (12471336, 12501473, 12401455, 12571369), and the Innovation Program for Quantum Science and Technology (2021ZD0302902). The research of X. Liu was supported by the National Natural Science Foundation of China under grants No.~12401466 and No.~12671413, Jiangsu Young Scientific and Technological Talents Promotion Programme, and Suzhou Young Scientific and Technological Talents Promotion Programme.

\vspace{3mm}

\noindent\textbf{Declaration of use of AI:}
The main idea originated with the authors and was generalized from their previous paper. ChatGPT 6.2 Astra was used to assist with some details of the proofs and in preparing an initial draft. The authors subsequently revised the manuscript and take full responsibility for its final content.

\end{document}